\documentclass[11pt,a4paper,reqno]{amsart}

\usepackage[T1]{fontenc}
\usepackage{lmodern}
\usepackage{amsmath,amssymb,amsthm,mathtools}
\usepackage{graphicx}
\usepackage{float}
\usepackage{microtype}
\usepackage[left=34mm,right=34mm,top=30mm,bottom=30mm]{geometry}
\usepackage[bookmarksnumbered=true,pdfstartview={XYZ null null 1.25}]{hyperref}
\hypersetup{
  pdftitle={Access to infinity from invariant Siegel disks of exponential maps},
  pdfauthor={Yuming Fu},
  pdfsubject={Complex dynamics and geometric function theory},
  pdfkeywords={exponential maps, invariant Siegel disks, internal rays, bounded type, accessibility}}
\allowdisplaybreaks[1]
\numberwithin{equation}{section}
\newtheorem{mainthm}{Theorem}

\newtheorem{lemma}{Lemma}[section]
\newtheorem{proposition}[lemma]{Proposition}

\theoremstyle{definition}

\newtheorem*{ques}{Question}

\newcommand{\D}{\mathbb{D}}
\newcommand{\C}{\mathbb{C}}
\newcommand{\T}{\mathbb{T}}
\newcommand{\R}{\mathbb{R}}
\newcommand{\Q}{\mathbb{Q}}
\newcommand{\Z}{\mathbb{Z}}
\newcommand{\dd}{\mathop{}\!\mathrm{d}}
\newcommand{\bC}{\widehat{\C}}
\newcommand{\e}{\mathrm{e}}
\newcommand{\ii}{\mathrm{i}}
\newcommand{\ph}{\phi}
\newcommand{\norm}[1]{\lVert #1\rVert}
\newcommand{\hyp}{d_\Delta}
\newcommand{\angd}{d_{\T}}
\newcommand{\inv}{(f|_\Delta)^{-1}}
\newcommand{\re}{\operatorname{Re}}
\DeclareMathOperator{\dist}{dist}
\DeclareMathOperator{\area}{area}
\DeclareMathOperator{\crad}{crad}
\DeclareMathOperator{\arsinh}{arsinh}
\newcommand{\step}[1]{\par\smallskip\noindent\textit{#1.}\enspace}

\title[Access to infinity from exponential Siegel disks]
  {Access to infinity from invariant Siegel disks of exponential maps}
\author[Y. Fu]{Yuming Fu}
\address{School of Mathematical Sciences, Shenzhen University,
  Shenzhen, 518060, P. R. China}
\email{yumingfuxy@szu.edu.cn}

\author[F. Yang]{FEI YANG}
\address{School of Mathematics, Nanjing University, Nanjing 210093, P. R. China}
\email{yangfei@nju.edu.cn}

\author[G. Zhang]{Gaofei Zhang}
\address{School of Mathematics, Nanjing University, Nanjing 210093, P. R. China}
\email{zhanggf@nju.edu.cn}

\date{\today}

\begin{document}
\begin{abstract}
Let $f(z)=\lambda e^z$ be the exponential map having an invariant Siegel disk $\Delta$ of
bounded type rotation number. We prove that the asymptotic value $0$ of $f$
is accessible from $\Delta$, and that on the two successive pullbacks of an
internal ray landing at $0$, the real part tends to $-\infty$ and
$+\infty$, respectively. This answers the question of access to
infinity raised by Baker and Dom\'inguez in 1999. These two rays together separate \(J(f)\) into distinct parts, showing that the Julia set $J(f)$ is disconnected in the plane.
\end{abstract}
\maketitle

\section{Introduction}\label{sec:intro}

An unbounded simply connected plane domain need not contain a curve tending to infinity. Given a domain $U\subset\mathbb C$, we say that a point $w\in\bC\setminus U$ is \textit{accessible from $U$} if there is a continuous injection $\gamma:[0,\infty)\to U$ such that $\gamma(t)\to w$ as $t\to\infty$.
It is well known that every unbounded Fatou component of a transcendental entire function is simply connected \cite{Bak84}. It is therefore natural to ask whether the dynamical nature of such a component imposes additional restrictions on its geometry that guarantee the accessibility of infinity. For instance, infinity is always accessible from a Baker domain \cite[Remark 1]{BD99}. For other types of unbounded Fatou components, however, the question is more subtle.
In 1999, Baker and Dom\'inguez studied the accessibility of infinity from unbounded invariant Fatou components and raised
the following question \cite[p.~439, paragraph -2]{BD99}:

\begin{ques}[Baker and Dom\'inguez]
Can infinity be accessible from an invariant Siegel disk of exponential maps?
\end{ques}

One may also refer \cite[Conjecture 7.3.2]{Rem03} and \cite[p.~816, Remark~2]{BFR15} for restating this question.
In this paper, we give an affirmative answer to the above question for exponential maps having an invariant
Siegel disk with a rotation number of bounded type. The key point is to find a
single internal ray landing at the finite asymptotic value.

Let $\alpha\in\R\setminus\Q$ be an irrational number. Every exponential map $z\mapsto\lambda e^z$ with $\lambda\in\C\setminus\{0\}$ having a fixed point of multiplier $p= e^{2\pi\ii\alpha}$ can be written as
\begin{equation}\label{eq:map}
f(z)=\lambda e^z=p e^{z-p},
\end{equation}
where $\lambda=p e^{-p}$ and $f(p)=f'(p)=p$.
If $\alpha$ is a Diophantine number, then by Siegel's theorem \cite{Sie42}, $f$ has an invariant Siegel disk $\Delta$ centered at $p$.
Note that $0$ is the only finite singular value (asymptotic value) of $f$ and $0\notin f(\Delta)=\Delta$.

Herman \cite{Her85} proved that if $\alpha$ is Diophantine, then the Siegel disk $\Delta$ is unbounded.
Rippon \cite{Rip94} proved that the singular value $0$ lies on its boundary for almost every rotation number $\alpha$.
Rempe \cite{Rem04}, and Buff and Fagella independently, established the latter property for every unbounded invariant exponential Siegel disk
(see also \cite{Rem08}).
In particular, these results imply that if $\alpha$ is a Diophantine number, then
\begin{equation}\label{eq:external}
 \Delta\ \text{is unbounded}\quad\text{and}\quad 0\in\partial\Delta.
\end{equation}
Some arithmetic restriction on $\alpha$ is necessary since $\Delta$ could be bounded for certain $\alpha$ \cite{Rem08}, \cite{Gey08}, \cite{ABC20}.

\begin{figure}[tbp]
  \centering
  \includegraphics[width=0.9\linewidth]{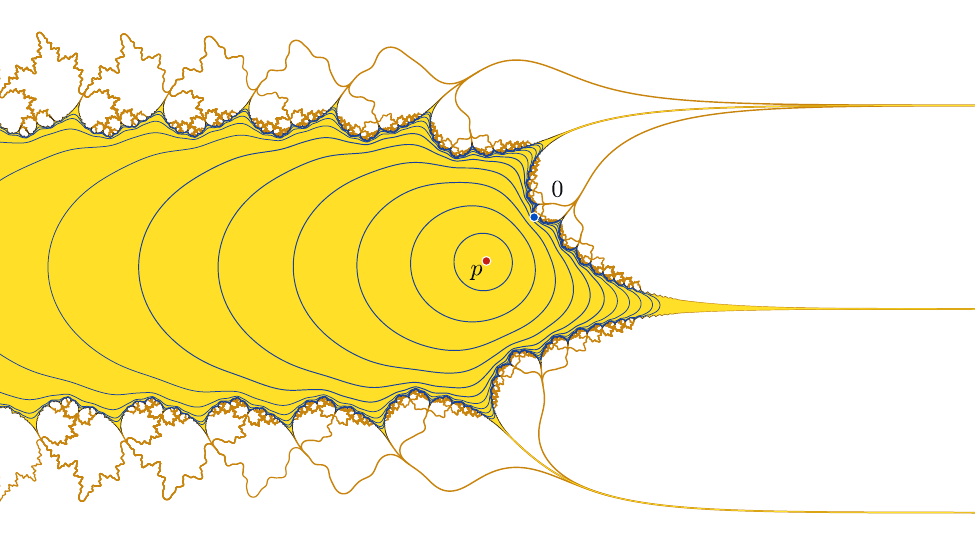}
  \caption{An illustration of an invariant exponential Siegel
  disk, where $\alpha=(\sqrt{5}-1)/2$ is the rotation number. See also \cite[Figure 2]{Zak10}. The red point marks the Siegel center $p$ and the blue point marks
  the asymptotic value $0$.}
  \label{fig:exp-siegel}
\end{figure}

An irrational number $\alpha\in(0,1)\setminus\Q$ is called \textit{bounded type} if the continued fraction expansion $[0;a_1,a_2,\cdots,a_n,\cdots]$ of $\alpha$ satisfies $\sup_n\{a_n\}<\infty$.
For the golden mean $\alpha=(\sqrt{5}-1)/2=[0;1,1,1,\cdots]$, Rempe
conjectured that infinity is accessible from the invariant Siegel disk of $f$ (see \cite[Conjecture~7.3.2]{Rem03}).
Figure \ref{fig:exp-siegel} illustrates the geometric structure of such a Siegel disk $\Delta$ near
the asymptotic value $0$.

\begin{mainthm}\label{thm:landing}
For any bounded type $\alpha$, the asymptotic value $0$ is accessible from the invariant Siegel disk $\Delta$ of the exponential map $f$.
\end{mainthm}

Let $\ph:\D\to\Delta$ be the Riemann map defined in the unit disk $\D$ normalized by $\ph(0)=p$ and $\ph'(0)>0$ such that
\begin{equation}\label{eq:conj}
 f(\ph(z))=\ph(pz)\quad\text{for}\quad z\in\D.
\end{equation}
For any $\xi\in\T=\partial\D$, the image $\ph([0,1)\xi)$ is called an \emph{internal ray} of $\Delta$.
We will prove that the access in Theorem \ref{thm:landing} can be taken to be an internal ray, and the first two pullbacks of this ray under $f|_\Delta$ tend to infinity
and these two rays together separate the Julia set of $f$.

\begin{mainthm}\label{thm:sep}
For any bounded type $\alpha$, there are two internal rays in
 the invariant Siegel disk $\Delta$ of the exponential map $f$ along which the real part tends to $-\infty$ and $+\infty$,
respectively. In particular, infinity is accessible from $\Delta$,
and the Julia set of $f$ is disconnected in $\C$.
\end{mainthm}

Theorem~\ref{thm:sep} answers the question of Baker and Dom\'inguez
and proves Rempe's conjecture on access to infinity for all rotation numbers of bounded type.
By \cite[Theorem~1.1 and Corollary~1.3]{BD99}, accessibility of infinity
implies that the directions of rays landing there are dense in $\T$
and that both $\partial\Delta$ and $J(f)$ are disconnected in $\C$.
It follows from \cite{BD00b} that $J(f)$ has uncountably many
components and is nowhere locally connected in $\C$. Moreover, according to Jov\'e and Fagella \cite[Corollary B]{JF25}, $\partial\Delta$ contains no periodic points of $f$.

The \textit{escaping set} of $f$ is defined as $I(f):=\{z\in\C:f^n(z)\to\infty\}$. Rempe also conjectured that the singular value $0$ is accessible from the escaping set of $f$ when $\Delta$ is of bounded type \cite[p.\,355]{Rem07b}.
He observed that access to $0$
from both $\Delta$ and $I(f)$ would imply that $J(f)$ and $I(f)$
are disconnected \cite[p.~72]{Rem11} and that $\partial\Delta$ contains uncountably many indecomposable continua \cite[Theorem 1.4]{Rem07b}.
For exponential maps we have $J(f)=\overline{I(f)}$ by \cite{Ere89}
and \cite[p.~995]{EL92}. Thus Theorem~\ref{thm:sep} also implies that
$I(f)$ is disconnected, without assuming access from $I(f)$.

In several other families of transcendental entire functions, results on the geometry of
Siegel disks imply that every boundary point is accessible. In particular, if the Siegel disk is a Jordan domain, then every boundary point is accessible.
For related results, we refer to \cite{Gey01}, \cite{Zha05}, \cite{KZ09}, \cite{Zak10}, \cite{Zha16}, \cite{YZZ26} and the references therein.
For further criteria concerning critical points on the boundaries of bounded Siegel disks, see \cite{GS03}, \cite{BF18} and \cite{CE18}.

\medskip
\noindent\textbf{Idea of the proof and organization of the paper.}
To prove Theorem~\ref{thm:landing}, we choose a point $w_k$ closest to $0$ on each hyperbolic circle of integer radius $k\ge1$ centered at $p$. The points $w_k$ tend to $0$, but they may lie on different internal rays. The key is to show that the directions of the rays through $w_k$ and $w_{k+1}$ differ by at most $C\e^{-k}$.

In Section~\ref{sec:geometry} we study the hyperbolic circles centered at $p$. On the circle of integer radius $k\ge1$, let $w_k$ be any point closest to $0$. We relate angular separation to hyperbolic distance and estimate how the iterates of a point are distributed on each circle.

In Section~\ref{sec:branches} we trace these orbits backwards. When an inverse branch reaches $0$, reversing it gives a bound on how far an iterate can separate points in a disk about $0$.

In Section~\ref{sec:common} we show that $w_k\to0$. For each large $k$, we find a single disk about $0$ on which the preceding estimates hold for many iterates. This disk contains both $w_k$ and $w_{k+1}$.

In Section~\ref{sec:landing} we use these estimates to prove the angular bound. Summing it gives a common limiting direction with error $O(\e^{-k})$. The limiting ray therefore passes within bounded hyperbolic distance of $w_k$ and, by distortion, lands at $0$. Its first two pullbacks give Theorem~\ref{thm:sep}.

\medskip
\noindent\textbf{Acknowledgments.}
This work was supported by NSFC (Grant Nos.~12526526 and 12571093).

\medskip
\noindent\textbf{Use of AI.}
The main ideas underlying the proofs in this paper emerged through discussions with ChatGPT. We also used ChatGPT to generate the figures, refine the exposition of parts of the proofs, and check the manuscript for typos. The authors have carefully verified all mathematical arguments.

\section{Geometry and rotation estimates}\label{sec:geometry}

In the following, we fix an integer $M\ge1$ and consider the bounded type rotation numbers in
\[
 \mathcal B_M:=\{\alpha=[0;a_1,a_2,\ldots]\in(0,1)\setminus\mathbb Q:
                 a_j\le M\text{ for every }j\ge1\}.
\]
Write $B(w,R)$ for the open Euclidean disk of center $w$ and radius
$R$. We use $\norm{x}=\dist(x,\Z)$ and the normalized angular distance
$\angd( e^{2\pi\ii x}, e^{2\pi\ii y})=\norm{x-y}$.
Unless indicated otherwise, positive constants $c,C$ may change
from line to line and depend only on $M$. We write $X\asymp Y$
if $cY\le X\le CY$.

We use the hyperbolic distance (i.e., the Poincar\'{e} distance) $\hyp$ of curvature $-1$.
Recall that $\ph:\D\to\Delta$ is the Riemann map normalized by $\ph(0)=p$ and $\ph'(0)>0$.
For $t\ge0$ and $\xi\in\T$, let
\begin{equation}\label{eq:radial}
 r(t):=\tanh(t/2),\quad \psi_\xi(t):=\ph(r(t)\xi)
\end{equation}
and
\begin{equation}
 \Gamma_t:=\ph(r(t)\T),\quad m_t:=\min_{w\in\Gamma_t}|w|.
\end{equation}
Thus $\hyp(p,\psi_\xi(t))=t$ and $f(\psi_\xi(t))=\psi_{p\xi}(t)$, which follows by taking $z=r(t)\xi$ in \eqref{eq:conj}.
Since $0\notin\Delta$, the minimum modulus principle gives
\[
m_t=\min_{|z|\le r(t)}|\ph(z)|>0.
\]
In particular, $m_0=|p|=1$.
The minimum $m_t$ is nonincreasing because the closed hyperbolic
disks bounded by the circles $\Gamma_t$ are nested.
By \eqref{eq:map} and the invariance of $\Gamma_t$ under $f$,
\begin{equation}\label{eq:depth}
 \log|f(w)|=\re w-\re p,\qquad
 \min_{w\in\Gamma_t}\re w=\re p+\log m_t.
\end{equation}

The \textit{conformal radius} $\rho(w)=\crad_\Delta(w)$ is $|F'(0)|$ for
any Riemann map $F:\D\to\Delta$ with $F(0)=w$.
Then $\rho(p)=|\ph'(0)|$. For $a\in\D$, let $w=\ph(a)$ and
$T_a(z)=(z+a)/(1+\bar a z)$. Since $\ph\circ T_a$ maps $\D$
conformally onto $\Delta$ and sends $0$ to $w$, we have
\[
 \rho(w)=|(\ph\circ T_a)'(0)|=(1-|a|^2)|\ph'(a)|.
\]
Taking $a=r(t)\xi$ therefore gives
\begin{equation}\label{eq:speed}
 |\psi_\xi'(t)|=|\ph'(r(t)\xi)|\,r'(t)
 =\tfrac12\bigl(1-r(t)^2\bigr)|\ph'(r(t)\xi)|
 =\tfrac12\rho(\psi_\xi(t)).
\end{equation}
The hyperbolic length element is $2|\textup{d} w|/\rho(w)$.
For every automorphism $G$ of $\Delta$ and every $w\in\Delta$, we have
\begin{equation}\label{eq:conf}
 \rho(G(w))=|G'(w)|\rho(w)\quad\text{and}\quad \rho(f(w))=|f(w)|\rho(w).
\end{equation}
The first identity follows from the chain rule applied to $G\circ F$
with $F(0)=w$. The second follows by $f'=f$.

Since $f$ is injective on $\Delta$ and has period $2\pi\ii$, each
vertical slice of $\Delta$ projects injectively modulo $2\pi$ in the
imaginary coordinate. Its total length is at most $2\pi$, so
\begin{equation}\label{eq:slice}
 \area\{w\in\Delta:a<\re w<b\}\le2\pi(b-a).
\end{equation}
Thus $\Delta$ contains no disk of radius greater than $\pi$.
Since also $0\notin\Delta$, the Schwarz lemma and the Koebe
one-quarter theorem give
\begin{equation}\label{eq:koebe}
 \dist(w,\partial\Delta)\le\rho(w)\le4\dist(w,\partial\Delta)
 \le4\min\{\pi,|w|\}\quad\text{for any}\ w\in\Delta.
\end{equation}

For $v,w\in\Delta$ we have
\begin{equation}\label{eq:distortion}
 \max\left\{\left|\log\frac{\rho(v)}{\rho(w)}\right|,
             \left|\log\frac{|v|}{|w|}\right|\right\}\le2\hyp(v,w).
\end{equation}
Indeed, take a Riemann map $F:\D\to\Delta$ with
$F(0)=w$ and $F(z)=v$. By Koebe distortion \cite{Dur83},
\[
  e^{-2\hyp(v,w)}\le
 \frac{\rho(v)}{\rho(w)}=(1-|z|^2)\frac{|F'(z)|}{|F'(0)|}
 \le e^{2\hyp(v,w)},
\]
since $ e^{\hyp(v,w)}=(1+|z|)/(1-|z|)$.
For the second bound, let $\gamma$ be the hyperbolic geodesic
from $w$ to $v$ in $\Delta$. By \eqref{eq:koebe},
\[
 \left|\log\frac{|v|}{|w|}\right|
 =\left|\re\int_\gamma\frac{\dd z}{z}\right|
 \le\int_\gamma\frac{|\dd z|}{|z|}
 \le4\int_\gamma\frac{|\dd z|}{\rho(z)}
 =2\hyp(v,w).
\]
Applying this bound along a ray attaining the minimum at time $s$ gives
\begin{equation}\label{eq:compare}
 m_u\le  e^{2(s-u)}m_s\quad\text{for}\quad 0\le u\le s.
\end{equation}

\begin{lemma}\label{lem:packing}
Let $E\subset\Delta$ be a set of points at pairwise hyperbolic
distance at least $\sigma>0$.
\begin{enumerate}
\item[\textup{(a)}] For $b>0$, each vertical strip of width $W$ contains
at most $C_{\sigma,b}(1+W)$ points $w\in E$ with $\rho(w)\ge b$.
\item[\textup{(b)}] For $r,D>0$ and $z\in\C$, the disk $B(z,Dr)$
contains at most $C_{\sigma,D}$ points $w\in E$ with $\rho(w)\ge r$.
\end{enumerate}
\end{lemma}
\begin{proof}
For each $w\in E$, choose a Riemann map $F_w:\D\to\Delta$ with
$F_w(0)=w$. By conformal invariance, $F_w(\tanh(\sigma/4)\D)$ is
the open hyperbolic disk of radius $\sigma/2$ centered at $w$.
These disks are pairwise disjoint by the separation hypothesis.
Applying the Koebe one-quarter theorem to
$z\mapsto F_w(\tanh(\sigma/4)z)$ gives
\[
 B\left(w,\frac{\tanh(\sigma/4)}{4}\rho(w)\right)
 \subset F_w\bigl(\tanh(\sigma/4)\D\bigr)
 \quad\text{with}\quad \rho(w)=|F_w'(0)|.
\]

In each part, let $S$ be any finite subset of the points to be counted.
In \textup{(a)}, the disks of radius $\frac{\tanh(\sigma/4)}{4}b$
centered at the points of $S$ are disjoint and lie in $\Delta$.
Enlarging the strip by this radius on each side and applying
\eqref{eq:slice} gives
\[
 \#S\cdot\pi\left(\frac{\tanh(\sigma/4)}{4}b\right)^2
 \le 2\pi\left(W+\frac{\tanh(\sigma/4)}{2}b\right).
\]
In \textup{(b)}, the disks of radius $\frac{\tanh(\sigma/4)}{4}r$
centered at the points of $S$ are disjoint and lie in the disk
centered at $z$ of radius $Dr+\frac{\tanh(\sigma/4)}{4}r$. Thus
\[
 \#S\cdot\pi\left(\frac{\tanh(\sigma/4)}{4}r\right)^2
 \le \pi\left(D+\frac{\tanh(\sigma/4)}{4}\right)^2r^2.
\]
Dividing by the area of one disk gives the asserted bounds
since $S$ was arbitrary.
\end{proof}

To apply Lemma~\ref{lem:packing} to finite orbits on $\Gamma_s$,
we relate hyperbolic distance to angular separation.
For $s\ge0$ and $\xi,\zeta\in\T$, the hyperbolic distance formula in \(\mathbb D\) gives
\begin{equation}\label{eq:circle}
 \sinh\!\left(\frac{\hyp(\psi_\xi(s),\psi_\zeta(s))}{2}\right)=\frac{r(s)|\xi-\zeta|}{1-r(s)^2}
 =\sinh(s)\sin\bigl(\pi\angd(\xi,\zeta)\bigr).
\end{equation}
For $s\ge1$ write $N(s)=\lfloor e^s\rfloor$. Given $K\ge1$, let
$N=\lfloor K e^s\rfloor$. Starting at any $x_{-1}\in\Gamma_s$, write
\begin{equation}\label{eq:orbit}
 x_i=f(x_{i-1})\quad(0\le i<N),\qquad
 x_i=\psi_{\xi_i}(s),\quad \rho_i=\rho(x_i)\quad(-1\le i<N).
\end{equation}
Thus $\xi_i=p\xi_{i-1}$ for $0\le i<N$.
Let $P_n/Q_n$ be the convergents of $\alpha$ in lowest terms, with
$P_0=0$ and $Q_0=1$.

\begin{lemma}\label{lem:orbit}
The $N+1$ points in \eqref{eq:orbit} are at pairwise hyperbolic
distance at least $\sigma(M,K)>0$. For $\lfloor N/2\rfloor\le j<N$,
\begin{equation}\label{eq:mesh}
 \max_{\xi\in\T}\min_{0\le i\le j}\angd(\xi,\xi_i)
 \le C_M e^{-s}/K.
\end{equation}
Moreover, if $h$ is the largest index with $Q_h\le N(s)$, then
$\hyp(y,f^{Q_h}(y))\le C$ for all $y\in\Gamma_s$.
\end{lemma}

\begin{proof}
Since $a_{n+1}\le M$, the recurrence and the
approximation estimate in \cite[(10.2.2) and~(10.9.1)]{HW08} give
\[
 Q_{n+1}\le(M+1)Q_n,\qquad
 \left|\alpha-\frac{P_n}{Q_n}\right|<\frac{1}{Q_nQ_{n+1}}.
\]

Let $k$ be the least index with $Q_k>2N$. Then
$Q_k\le(M+1)Q_{k-1}\le2(M+1)N$. For $-1\le i<j<N$, put $m=j-i$.
Since $1\le m\le N<Q_k$ and $P_k,Q_k$ are coprime,
$\norm{mP_k/Q_k}\ge1/Q_k$. Hence
\begin{equation}
\begin{split}
 \angd(\xi_i,\xi_j)=\norm{m\alpha}\ge &~\norm{m\frac{P_k}{Q_k}}-m|\alpha-\frac{P_k}{Q_k}| \\
 >&~\frac{1}{Q_k}-\frac{m}{Q_kQ_{k+1}}
 \ge\frac{1}{2Q_k}\ge\frac{1}{4(M+1)N}.
 \end{split}
\end{equation}
By \eqref{eq:circle} and $\sin(\pi x)\ge2x$ for $0\le x\le1/2$,
\[
 \sinh\!\left(\frac{\hyp(x_i,x_j)}{2}\right)
 \ge\frac{\sinh s}{2(M+1)N}
 \ge\frac{1- e^{-2}}{4(M+1)K},
\]
which proves the separation bound.

To prove \eqref{eq:mesh}, fix $\lfloor N/2\rfloor\le j<N$ and let
$n$ be the largest index such that $Q_n\le j+1$. Then
$Q_n\le j+1<Q_{n+1}$. Recall from \eqref{eq:orbit} that
$x_0=\psi_{\xi_0}(s)$ and that for $0\le\nu<Q_n$,
\[
 \xi_\nu=p^\nu\xi_0= e^{2\pi\ii\nu\alpha}\xi_0.
\]
Compare these directions with those obtained by replacing $\alpha$
by its convergent $P_n/Q_n$. Set
\[
 \eta_\nu= e^{2\pi\ii\nu P_n/Q_n}\xi_0
 \quad\text{for}\quad 0\le\nu<Q_n.
\]
Since $P_n$ and $Q_n$ are coprime, the points
$\eta_0,\ldots,\eta_{Q_n-1}$ divide $\T$ into $Q_n$ arcs of equal
length. For each $0\le\nu<Q_n$, we have
\[
 \angd(\xi_\nu,\eta_\nu)\le \nu\left|\alpha-\frac{P_n}{Q_n}\right|
 <\frac{1}{Q_{n+1}}.
\]
Every $\xi\in\T$ lies within $1/(2Q_n)$ of some $\eta_\nu$ with
$\nu<Q_n\le j+1$. Thus
\begin{equation}
\begin{split}
 \min_{0\le i\le j}\angd(\xi,\xi_i)\le \angd(\xi,\xi_\nu)
 \le&~\frac{1}{2Q_n}+\frac{1}{Q_{n+1}}\\
 \le&~\frac{M+1}{2(j+1)}+\frac{1}{j+1}\le\frac{M+3}{K} e^{-s},
 \end{split}
\end{equation}
where we used $2(j+1)\ge N+1>K e^s$.

Finally, $Q_{h+1}\ge N(s)+1> e^s$, so
$\norm{Q_h\alpha}\le|Q_h\alpha-P_h|<1/Q_{h+1}< e^{-s}$.
For every $y=\psi_\xi(s)\in\Gamma_s$ we have
$f^{Q_h}(y)=\psi_{p^{Q_h}\xi}(s)$, so \eqref{eq:circle} gives
\[
 \sinh\!\left(\frac{\hyp(y,f^{Q_h}(y))}{2}\right)
 \le\pi\sinh s\,\norm{Q_h\alpha}<\frac{\pi}{2}.
\]
The proof is complete.
\end{proof}

\section{Continuation of inverse branches}\label{sec:branches}

We first estimate the radius of univalence of $f^n$ at $0$.
Set $f^0=\operatorname{id}$, $R_0=\infty$ and
\[
 R_n=\sup\{R>0:f^n\text{ is univalent on }B(0,R)\}\qquad(n\ge1).
\]
Every iterate has nonvanishing derivative, so $R_n>0$. Injectivity
of $f^n$ implies injectivity of each earlier iterate on the same
disk. Thus $R_n$ is nonincreasing.

\begin{lemma}\label{lem:upper}
For $s\ge1$ we have $R_{N(s)}\le C m_s$.
\end{lemma}
\begin{proof}
Choose $x\in\Gamma_s$ with $|x|=m_s$ and set $y=\inv(x)\in\Gamma_s$.
Let $h$ be the largest index with $Q_h\le N(s)$. By
Lemma~\ref{lem:orbit}, $\hyp(y,f^{Q_h}(y))\le C$. Hence
$\rho(f^{Q_h}(y))\asymp\rho(y)$ by \eqref{eq:distortion}.
Since $f^{Q_h-1}$ is an automorphism of $\Delta$ taking $x$ to
$f^{Q_h}(y)$, \eqref{eq:conf} gives
\begin{equation}\label{eq:derreturn}
 |(f^{Q_h-1})'(x)|=\frac{\rho(f^{Q_h}(y))}{\rho(x)}
 =\frac{\rho(f^{Q_h}(y))}{m_s\rho(y)}\asymp m_s^{-1}.
\end{equation}

Let $R>0$ be such that $f^{Q_h}=f\circ f^{Q_h-1}$ is univalent
on $B(0,R)$. Then $f^{Q_h-1}$ is univalent there and $f$ is
injective on $f^{Q_h-1}(B(0,R))$. By the $2\pi\ii$-periodicity
of $f$, this image contains no disk of radius greater than $\pi$.
If $R>m_s$, the Koebe one-quarter theorem applied to $f^{Q_h-1}$
on $B(x,R-m_s)\subset B(0,R)$ therefore gives
\[
 \frac{R-m_s}{4}\,\bigl|(f^{Q_h-1})'(x)\bigr|\le\pi.
\]
It follows from \eqref{eq:derreturn} that $R\le C m_s$, which also
holds when $R\le m_s$. Taking the supremum over $R$ yields
$R_{N(s)}\le R_{Q_h}\le C m_s$.
\end{proof}

We next consider inverse branches along a finite orbit.
Fix $s\ge1$, $K\ge1$ and an orbit as in \eqref{eq:orbit}.
For $0\le i\le j<N$, let $g_{i,j}$ be the inverse germ of $f^{j-i}$
at $x_j$ taking $x_j$ to $x_i$. Let $r_{i,j}$ be the supremum of
the radii $R$ for which $g_{i,j}$ extends to a holomorphic map
$B(x_j,R)\to\C\setminus\{0\}$. Define $r_{j+1,j}=\infty$.

Write $z_n=f^n(0)$ for $n\ge0$. For $n\ge1$, let $\tau_n$ be the
supremum of the radii $R$ for which the inverse germ of $f^n$
taking $z_n$ to $0$ extends holomorphically to $B(z_n,R)$.
Here zeros are allowed.

All extensions are single-valued. By uniqueness, extensions to
nested disks agree and define a branch on the open disk of the
supremal radius. Each branch remains a right inverse of the
corresponding iterate by the identity theorem, hence is univalent.
In particular, $0<\tau_n\le |z_n|$ since $f^n$ omits $0$ for $n\ge1$.

\begin{lemma}\label{lem:radii}
The supremal radius of holomorphic extension of $g_{i,j}$ about
$x_j$, allowing zeros, is $r_{i+1,j}$. Consequently,
$r_{0,j}\le\cdots\le r_{j,j}<r_{j+1,j}$. Moreover,
\begin{equation}\label{eq:first}
 \frac{\rho_j}{4}\le r_{i,j}\le\frac{4\rho_j}{\rho_{i-1}}
 \quad\text{for}\quad 0\le i\le j.
\end{equation}
If $r_{i,j}<r_{i+1,j}$ and $n=j-i$, then
\begin{equation}\label{eq:zero}
 g_{i,j}(z_n)=0\quad\text{and}\quad |z_n-x_j|=r_{i,j}.
\end{equation}
If also $n\ge1$,
\begin{equation}\label{eq:change}
 r_{i+1,j}-r_{i,j}\le\tau_n\le r_{i+1,j}+r_{i,j}.
\end{equation}
\end{lemma}
\begin{proof}
For $i<j$ we have $f\circ g_{i,j}=g_{i+1,j}$ as germs at $x_j$.
Since $f$ omits $0$, any holomorphic extension of $g_{i,j}$ gives
a zero-free extension of $g_{i+1,j}$ on the same disk. Conversely,
if $g_{i+1,j}$ extends without zeros to a disk about $x_j$, simple
connectivity gives a holomorphic logarithm of $g_{i+1,j}/\lambda$
there. As $g_{i+1,j}(x_j)=\lambda e^{x_i}$, we can choose the
logarithm with value $x_i$ at $x_j$. It extends $g_{i,j}$ by local
injectivity of $f$ at $x_i$. Thus the unrestricted radius is
$r_{i+1,j}\ge r_{i,j}$. For $i=j$, we have $g_{j,j}=\operatorname{id}$,
so $r_{j,j}=|x_j|$ and the unrestricted radius is $r_{j+1,j}=\infty$.
This also gives \eqref{eq:zero} for $n=0$.

For every $0\le i\le j$, the automorphism $(f^{j-i}|_\Delta)^{-1}$
takes $x_j$ to $x_i$ and thus extends $g_{i,j}$ to $\Delta$.
This extension has no zeros since $0\notin\Delta$. As
$B(x_j,\rho_j/4)\subset\Delta$ by \eqref{eq:koebe}, we have
$r_{i,j}\ge\rho_j/4$. Moreover, \eqref{eq:conf} gives
\begin{equation}\label{eq:gprime}
 |g_{i,j}'(x_j)|=\rho_i/\rho_j.
\end{equation}
By the Koebe one-quarter theorem and \eqref{eq:gprime},
\[
 B\left(x_i,\frac{r_{i,j}\rho_i}{4\rho_j}\right)
 \subset g_{i,j}\bigl(B(x_j,r_{i,j})\bigr)
 \subset\C\setminus\{0\}.
\]
Hence $r_{i,j}\rho_i/(4\rho_j)\le |x_i|$. Since
$\rho_i=|x_i|\rho_{i-1}$ by \eqref{eq:conf}, this gives the upper
bound in \eqref{eq:first}.

Now suppose that $i<j$ and $r_{i,j}<r_{i+1,j}$, and set $n=j-i$.
The extension of $g_{i,j}$ to $B(x_j,r_{i+1,j})$ must have a zero,
since otherwise $r_{i,j}\ge r_{i+1,j}$. At any such zero $z$ we have
$z=f^n(g_{i,j}(z))=f^n(0)=z_n$. Thus $z_n$ is the unique zero in
this disk, and $r_{i,j}=|z_n-x_j|$ by definition, proving \eqref{eq:zero}.

Since $(f^n)'(0)\ne0$, the germ of $g_{i,j}$ at $z_n$ is the
inverse germ defining $\tau_n$. Restricting $g_{i,j}$ to
$B(z_n,r_{i+1,j}-r_{i,j})\subset B(x_j,r_{i+1,j})$ gives
$\tau_n\ge r_{i+1,j}-r_{i,j}$. If $\tau_n>r_{i+1,j}+r_{i,j}$, then
\[
 B(x_j,r_{i+1,j})\subsetneq B(x_j,\tau_n-r_{i,j})\subset B(z_n,\tau_n).
\]
The inverse branch on $B(z_n,\tau_n)$ would agree with $g_{i,j}$
near $z_n$ and hence on $B(x_j,r_{i+1,j})$ by the identity theorem.
This contradicts the maximality of $r_{i+1,j}$ and proves \eqref{eq:change}.
\end{proof}

Fix $D\ge1$. If $r_{0,j}\le D\rho_j$, the successive radii must
traverse $[D\rho_j,2D\rho_j]$. Call $(i,j)$ \emph{relevant} if
$[r_{i,j},r_{i+1,j}]$ meets this interval in a set of positive length.
Write $u_{i,j}=\log(r_{i+1,j}/r_{i,j})$, with $u_{j,j}=+\infty$.
We bound the contribution of small increases over all endpoints.

\begin{lemma}\label{lem:small}
For $0<\delta<1/4$,
\[
 \sum_{\substack{(i,j)\ \mathrm{relevant}\\0<u_{i,j}<\delta}}u_{i,j}
 \le C N\delta(1+|\log\delta|),
\]
where $C$ depends only on $M,K,D$.
\end{lemma}
\begin{proof}
Fix $1\le n<N$ and let $\mathcal J_n$ be the set of indices
$n\le j<N$ for which $(j-n,j)$ is relevant and $0<u_{j-n,j}<\delta$.
For $j\in\mathcal J_n$, let $i=j-n$. Relevance gives
$r_{i,j}<2D\rho_j$ and $r_{i+1,j}>D\rho_j$.
Since $1+u_{i,j}\le e^{u_{i,j}}=r_{i+1,j}/r_{i,j}<2$,
\eqref{eq:zero} and \eqref{eq:change} give
\[
 \begin{aligned}
  \tfrac12 D\rho_j &< r_{i,j}=|x_j-z_n|<2D\rho_j,\quad \text{and}\\
  u_{i,j}r_{i,j} &\le r_{i+1,j}-r_{i,j}\le\tau_n
  \le r_{i+1,j}+r_{i,j}<6D\rho_j.
 \end{aligned}
\]

Set $t_k=2^k\tau_n/(6D)$ for $k\ge0$. Since $\rho_j>t_0$, the
intervals $[t_k,2t_k)$ cover all the values $\rho_j$ for
$j\in\mathcal J_n$. Whenever $t_k\le\rho_j<2t_k$, we have
\[
 x_j\in B(z_n,4Dt_k)\quad\text{and}\quad
 u_{i,j}<\min\left\{\delta,\frac{2\tau_n}{Dt_k}\right\}
 =\min\{\delta,12\cdot2^{-k}\}.
\]
By Lemma~\ref{lem:orbit}, the points $x_j$ are pairwise separated
by at least $\sigma(M,K)$ in the hyperbolic metric. Since
$\rho_j\ge t_k$, Lemma~\ref{lem:packing}\textup{(b)} bounds the
number of such indices by $C=C(M,K,D)$, uniformly in $n$ and $k$.

Splitting the sum at $L=\lceil\log_2(1/\delta)\rceil$, we obtain
\[
 \sum_{j\in\mathcal J_n}u_{j-n,j}
 \le C\sum_{k\ge0}\min\{\delta,12\cdot2^{-k}\}
 \le C\bigl(L\delta+24\cdot2^{-L}\bigr)
 \le C'\delta(1+|\log\delta|).
\]
Since $u_{j,j}=\infty$, summing over \(1\le n< N\) counts each term exactly once and gives
\[
  \sum_{\substack{(i,j)\ \mathrm{relevant}\\0<u_{i,j}<\delta}}u_{i,j}
 =\sum_{n=1}^{N-1}\sum_{j\in\mathcal J_n}u_{j-n,j}
  \le CN\delta(1+|\log\delta|).
\]
\end{proof}

\begin{proposition}\label{prop:disks}
For $K,D\ge1$ there are constants $0<b\le1$ and $A\ge1$ depending
only on $M,K,D$ with the following property. For every $s\ge1$ and
every orbit as in \eqref{eq:orbit}, all but at most $N/4$ indices
$0\le j<N$ satisfy \textup{(i)} or \textup{(ii)} below.
\begin{enumerate}
 \item[\textup{(i)}] $r_{0,j}>D\rho_j$.
 \item[\textup{(ii)}] There exists $0\le i\le j$ such that, for $n=j-i$,
 \begin{equation}\label{eq:disks}
  \rho_{i-1}\ge b,\quad R_n\ge b\rho_i,\quad\text{and}\quad
  f^n(B(0,b\rho_i))\subset B(x_j,A\rho_j).
 \end{equation}
\end{enumerate}
\end{proposition}

\begin{proof}
With $C=C(M,K,D)$ from Lemma~\ref{lem:small}, choose $0<\delta<1/4$
so that $C\delta(1+|\log\delta|)<(\log 2)/4$.
Let $E$ consist of the indices $j$ for which \textup{(i)} fails
and $u_{i,j}<\delta$ for every relevant pair $(i,j)$.
For $j\in E$, we have $r_{0,j}\le D\rho_j$ and $r_{j+1,j}=\infty$.
By monotonicity (Lemma~\ref{lem:radii}), the intervals
$[r_{i,j},r_{i+1,j}]$ corresponding to relevant pairs cover
$[D\rho_j,2D\rho_j]$ up to endpoints. Hence
\[
 \sum_{\substack{0\le i\le j\\(i,j)\ \mathrm{relevant}}}u_{i,j} = \sum_{\substack{0\le i\le j\\(i,j)\ \mathrm{relevant}}}\int_{r_{i,j}}^{r_{i+1,j}}\frac{\dd t}{t} \ge \int_{D\rho_j}^{2D\rho_j}\frac{\dd t}{t} = \log 2.
\]
Summing over $j\in E$ and applying Lemma~\ref{lem:small}, we obtain
\[
 (\#E)\log 2
 \le\sum_{j\in E}\ \sum_{\substack{0\le i\le j\\(i,j)\ \mathrm{relevant}}}
 u_{i,j}
 \le CN\delta(1+|\log\delta|)<\frac{N}{4}\log 2.
\]

Fix $j\notin E$ for which \textup{(i)} fails and choose a relevant
pair $(i,j)$ with $u_{i,j}\ge\delta$. Let $n=j-i$. By \eqref{eq:first},
relevance and the choice of $(i,j)$, we have
\[
 \frac{\rho_j}{4}\le r_{i,j}<2D\rho_j\quad\text{and}\quad
  e^{\delta/2}r_{i,j}< e^\delta r_{i,j}\le r_{i+1,j}.
\]
By Lemma~\ref{lem:radii}, $g_{i,j}$ is univalent on
$B(x_j, e^{\delta/2}r_{i,j})$, with $g_{i,j}(z_n)=0$ and
$|z_n-x_j|=r_{i,j}$. This includes $i=j$, when $g_{j,j}$ is the
identity and $z_0=0$.

Since $|z_n-x_j|/( e^{\delta/2}r_{i,j})= e^{-\delta/2}$, the Koebe
distortion theorem on this disk and \eqref{eq:gprime} give
\[
|x_i|=|g_{i,j}(x_j)-g_{i,j}(z_n)|
\le\frac{r_{i,j}}{(1- e^{-\delta/2})^2}\frac{\rho_i}{\rho_j}
\le\frac{2D\rho_i}{(1- e^{-\delta/2})^2},
\]
and
\[
  |g_{i,j}'(z_n)|\ge
  \frac{1- e^{-\delta/2}}{(1+ e^{-\delta/2})^3}\frac{\rho_i}{\rho_j}.
\]
Hence $\rho_{i-1}=\rho_i/|x_i|\ge(1- e^{-\delta/2})^2/(2D)$
by \eqref{eq:conf}. Since
\[
 B\bigl(z_n,( e^{\delta/2}-1)r_{i,j}\bigr)
 \subset B(x_j, e^{\delta/2}r_{i,j}),
\]
the Koebe one-quarter theorem on the smaller disk shows that
$g_{i,j}\bigl(B(x_j, e^{\delta/2}r_{i,j})\bigr)$ contains a disk
centered at $0$ of radius
\[
 \frac{( e^{\delta/2}-1)r_{i,j}}{4}|g_{i,j}'(z_n)|
 \ge\frac{ e^{\delta/2}(1- e^{-\delta/2})^2}{16(1+ e^{-\delta/2})^3}\rho_i
 \ge\frac{(1- e^{-\delta/2})^2}{128}\rho_i.
\]

Take $b=(1- e^{-\delta/2})^2/(128D)$ and $A=2D e^{\delta/2}$,
which depend only on $M,K,D$. Then $\rho_{i-1}\ge b$ and
\[
 B(0,b\rho_i)\subset g_{i,j}\bigl(B(x_j, e^{\delta/2}r_{i,j})\bigr).
\]
Since $f^n\circ g_{i,j}=\operatorname{id}$ on $B(x_j, e^{\delta/2}r_{i,j})$,
the map $f^n$ is univalent on $B(0,b\rho_i)$ and
\[
 f^n(B(0,b\rho_i))\subset B(x_j, e^{\delta/2}r_{i,j})
 \subset B(x_j,A\rho_j).
\]
This proves \eqref{eq:disks}.
\end{proof}

\section{A common disk about the asymptotic value}\label{sec:common}

For $t\ge0$, define
\[
P(t):=\max_{w\in\Gamma_t}\rho(w).
\]
We apply Proposition~\ref{prop:disks} twice. In the first application,
we consider long orbits starting at arbitrary points of $\Gamma_s$.
By comparing conformal radii on $\Gamma_s$ and $\Gamma_{s+1}$, we
obtain a uniform lower bound $P(s)\ge a>0$ for $s\ge2$. In the second
application, we take $K=1$ and $D=4/a$. Using this lower bound, we
choose $x_{-1}\in\Gamma_s$ so that $r_{0,j}\le D\rho_j$ for every
$0\le j<N$, ruling out alternative \textup{(i)}.

\begin{lemma}\label{lem:thick}
There is an $a\in(0,1]$ depending only on $M$ such that
$P(s)\ge a$ for every $s\ge2$.
\end{lemma}

\begin{proof}
For $s\ge2$ define
\[
 h_s(\xi)=\log\frac{\rho(\psi_\xi(s+1))}{\rho(\psi_\xi(s))}
 \quad\text{with}\quad \xi\in\T.
\]
Since $\ph'$ has no zeros in $\D$, $\log|\ph'|$ is harmonic there.
By the mean value property,
\[
 \int_0^1\log|\ph'(r(s) e^{2\pi\ii\theta})|\,\dd\theta = \int_0^1\log|\ph'(r(s+1) e^{2\pi\ii\theta})|\,\dd\theta = \log|\ph'(0)|.
\]
Thus, when we use \eqref{eq:speed} to average $h_s$ over $\T$,
the two terms involving $\log|\ph'|$ cancel, giving
\begin{equation}\label{eq:mean}
 \int_0^1 h_s( e^{2\pi\ii\theta})\,\dd\theta
 =\log\frac{1-r(s+1)^2}{1-r(s)^2}
 =-\int_s^{s+1}r(v)\,\dd v<-\tfrac12,
\end{equation}
since $\frac{\dd}{\dd v}\log(1-r(v)^2)=-r(v)$ and
$r(v)\ge\tanh 1>1/2$ for $v\ge s$.

To prove the lemma by contradiction, we first show that if $P(s)$ is
sufficiently small, then the oscillation of $h_s$ is at most $1/4$.

For $K\ge1$ and $D\ge4$, take $b=b(M,K,D)$ from
Proposition~\ref{prop:disks}. Suppose $P(s)<b$ and take any orbit
as in \eqref{eq:orbit}. Since $\rho_{i-1}\le P(s)<b$ for all
$0\le i<N$, alternative \textup{(ii)} is impossible. Thus at least
$3N/4$ indices satisfy \textup{(i)}. Fix one such
$j\ge\lfloor N/2\rfloor$. By Lemma~\ref{lem:radii},
$r_{i,j}\ge r_{0,j}>D\rho_j$, so every $g_{i,j}$ with $0\le i\le j$
extends univalently to $B(x_j,D\rho_j)$.

Since $\hyp(x_j,\psi_{\xi_j}(s+v))=v$ for $0\le v\le1$,
\eqref{eq:speed} and \eqref{eq:distortion} give
\[
 \int_s^{s+1}|\psi_{\xi_j}'(t)|\,\dd t = \frac{1}{2}\int_0^{1} \rho(\psi_{\xi_j}(s+v))\,\dd v
 \le\tfrac12\int_0^1 \rho(\psi_{\xi_j}(s))  e^{2v}\,\dd v
 =\tfrac14( e^2-1)\rho_j<2\rho_j.
\]
Hence the arc $\psi_{\xi_j}([s,s+1])$ lies in the component of
$B(x_j,D\rho_j)\cap\Delta$ containing $x_j$. On this component $g_{i,j}$ agrees
with the automorphism $(f^{j-i}|_\Delta)^{-1}$ by the identity
theorem, since their germs at $x_j$ coincide. In particular, for
$y=\psi_{\xi_j}(s+1)$, \eqref{eq:conj} gives
$g_{i,j}(y)=\psi_{\xi_i}(s+1)$.

Let $q=|y-x_j|/(D\rho_j)<2/D\le1/2$. Koebe distortion on
$B(x_j,D\rho_j)$ gives
\[
 \frac{1-q}{(1+q)^3}\le
 \frac{|g_{i,j}'(y)|}{|g_{i,j}'(x_j)|}\le\frac{1+q}{(1-q)^3}.
\]
The transformation rule for $\rho$ at $x_j$ and $y$, together with
$\log(1+q)\le q$ and $-\log(1-q)\le2q$, gives
\begin{equation}\label{eq:variation}
 |h_s(\xi_i)-h_s(\xi_j)|
 =\left|\log\frac{|g_{i,j}'(y)|}{|g_{i,j}'(x_j)|}\right|
 \le 7q\le 14/D.
\end{equation}

For each $\xi\in\T$, choose $0\le i\le j$ with
$\angd(\xi,\xi_i)\le C_M e^{-s}/K$ by \eqref{eq:mesh}.
For both $t=s$ and $t=s+1$, \eqref{eq:circle} gives
\[
 \hyp(\psi_\xi(t),\psi_{\xi_i}(t))
 \le 2\pi\sinh(t)\angd(\xi,\xi_i)\le\frac{\pi\e C_M}{K}.
\]
Applying \eqref{eq:distortion} at both radii and using
\eqref{eq:variation}, we obtain
\[
 |h_s(\xi)-h_s(\xi_j)|
 \le |h_s(\xi)-h_s(\xi_i)|+|h_s(\xi_i)-h_s(\xi_j)|
 \le\frac{4\pi\e C_M}{K}+\frac{14}{D}.
\]
Choose $K$ and $D$ sufficiently large, depending only on $M$, so that
the last bound is at most $1/8$. Set $a=b(M,K,D)$. Since the same $j$ works for every
$\xi$, we have $\max_\T h_s-\min_\T h_s\le1/4$ whenever $P(s)<a$.
By \eqref{eq:mean}, this implies $\max_\T h_s\le-1/4$ and hence
$P(s+1)\le e^{-1/4}P(s)<a$.

If $P(s_0)<a$ for some $s_0\ge2$, we can therefore iterate this
bound. By \eqref{eq:distortion} along each ray,
\[
 P(s_0+k+v)\le e^{2v}P(s_0+k)\le e^{2-k/4}P(s_0)
 \quad \text{for}\quad k=0,1,\ldots,\ 0\le v\le1.
\]
Since $P(t)\le4\pi$ by \eqref{eq:koebe}, it follows that
$\int_0^\infty P(t)\,\dd t<\infty$. Every $w\in\Delta$ has the
form $w=\psi_\xi(t)$, so \eqref{eq:speed} gives
\[
 |w-p|\le\int_0^t|\psi_\xi'(v)|\,\dd v
 \le\tfrac12\int_0^\infty P(v)\,\dd v.
\]
This contradicts the unboundedness of $\Delta$ in \eqref{eq:external}.
\end{proof}

We now seek a single index $i$ for which
\eqref{eq:disks} holds for a positive proportion of the endpoints $x_j$.
For each $s\ge2$, take $K=1$, $N=N(s)$ and choose
$x_{-1}\in\Gamma_s$ with $\rho_{-1}\ge a$ by Lemma~\ref{lem:thick}.
Apply Proposition~\ref{prop:disks} with $D=4/a$. From now on $b,A$
denote the constants from this application. Both depend only on $M$.
By \eqref{eq:first} with $i=0$, we have
$r_{0,j}\le4\rho_j/\rho_{-1}\le D\rho_j$, so alternative
\textup{(i)} of Proposition~\ref{prop:disks} is impossible.
Let $\mathcal G$ be the set of indices $j$ satisfying alternative
\textup{(ii)} of Proposition~\ref{prop:disks}. Then $|\mathcal G|\ge3N/4$.
For each $j\in\mathcal G$ fix one index $i_j$ as in \eqref{eq:disks}.

\begin{lemma}\label{lem:common}
There exists an index $i$ such that $|x_i|\le C m_s$ and
$\#\{j\in\mathcal G:i_j=i\}\ge cN$.
\end{lemma}

\begin{proof}
Let $I=\{i_j:j\in\mathcal G\}$ and, for $i\in I$, set
$\mathcal G_i=\{j\in\mathcal G:i_j=i\}$. Fix $i\in I$ and write
$i+n=\max\mathcal G_i$. Since $i_j\le j$, we have $0\le n<N$ and
$\mathcal G_i\subseteq\{i,\ldots,i+n\}$. By \eqref{eq:disks} at
$j=i+n$ and \eqref{eq:conf},
\[
 \rho_{i-1}\ge b\quad\text{and}\quad b^2|x_i|\le b\rho_i\le R_n.
\]
If $n\ge3$, then $1\le\log n\le s$ since $n<N$, and $N(\log n)=n$.
Lemma~\ref{lem:upper} and \eqref{eq:compare} give
\[
 b^2|x_i|\le R_n\le C m_{\log n}
 \le C e^{2s}m_s/n^2.
\]
If $n\le2$, then $|x_i|=\rho_i/\rho_{i-1}\le4\pi/b$ by
\eqref{eq:koebe}, while \eqref{eq:compare} gives
$1=m_0\le e^{2s}m_s$. Thus in both cases
$(n+1)^2|x_i|\le C e^{2s}m_s$. Since $ e^s\le2N$, it follows that
\[
 |\mathcal G_i|\le n+1\le C N\left(\frac{m_s}{|x_i|}\right)^{1/2}.
\]

Since $|x_i|\ge m_s$, the sets
\[
 I_k=\{i\in I: e^k m_s\le |x_i|< e^{k+1}m_s\},
 \quad\text{for}\quad k=0,1,\ldots,
\]
partition $I$. For $i\in I_k$, \eqref{eq:depth} gives
$k\le\re x_{i-1}-\re p-\log m_s<k+1$.
Thus the points in $E_k=\{x_{i-1}:i\in I_k\}$ lie in a vertical strip
of width one and satisfy $\rho_{i-1}\ge b$. By Lemma~\ref{lem:orbit}, these
points, including $x_{-1}$ if $0\in I_k$, are at pairwise hyperbolic
distance at least $\sigma=\sigma(M,1)$.
Lemma~\ref{lem:packing}\textup{(a)} with $W=1$ therefore gives
\[
 |I_k|=\#E_k\le C_{\sigma,b}(1+1)=2C_{\sigma,b}.
\]
Since $\sigma$ and $b$ depend only on $M$, so does $C_{\sigma,b}$. Consequently,
\[
 \#\{j\in\mathcal G:i_j\in I_k\}
 =\sum_{i\in I_k}|\mathcal G_i|\le C N e^{-k/2}.
\]

Choose an integer $k_0=k_0(M)\ge1$ such that
$C\sum_{k\ge k_0} e^{-k/2}\le1/4$. Since $|\mathcal G|\ge3N/4$,
at least $N/2$ indices $j\in\mathcal G$ have
$i_j\in\bigcup_{k=0}^{k_0-1} I_k$. This union contains at most
$2C_{\sigma,b}k_0$ indices, so some $i$ in it satisfies
$|\mathcal G_i|\ge N/(4C_{\sigma,b}k_0)$ and $|x_i|< e^{k_0}m_s$.
\end{proof}

\begin{figure}[!ht]
  \centering
  \includegraphics[width=.78\linewidth]{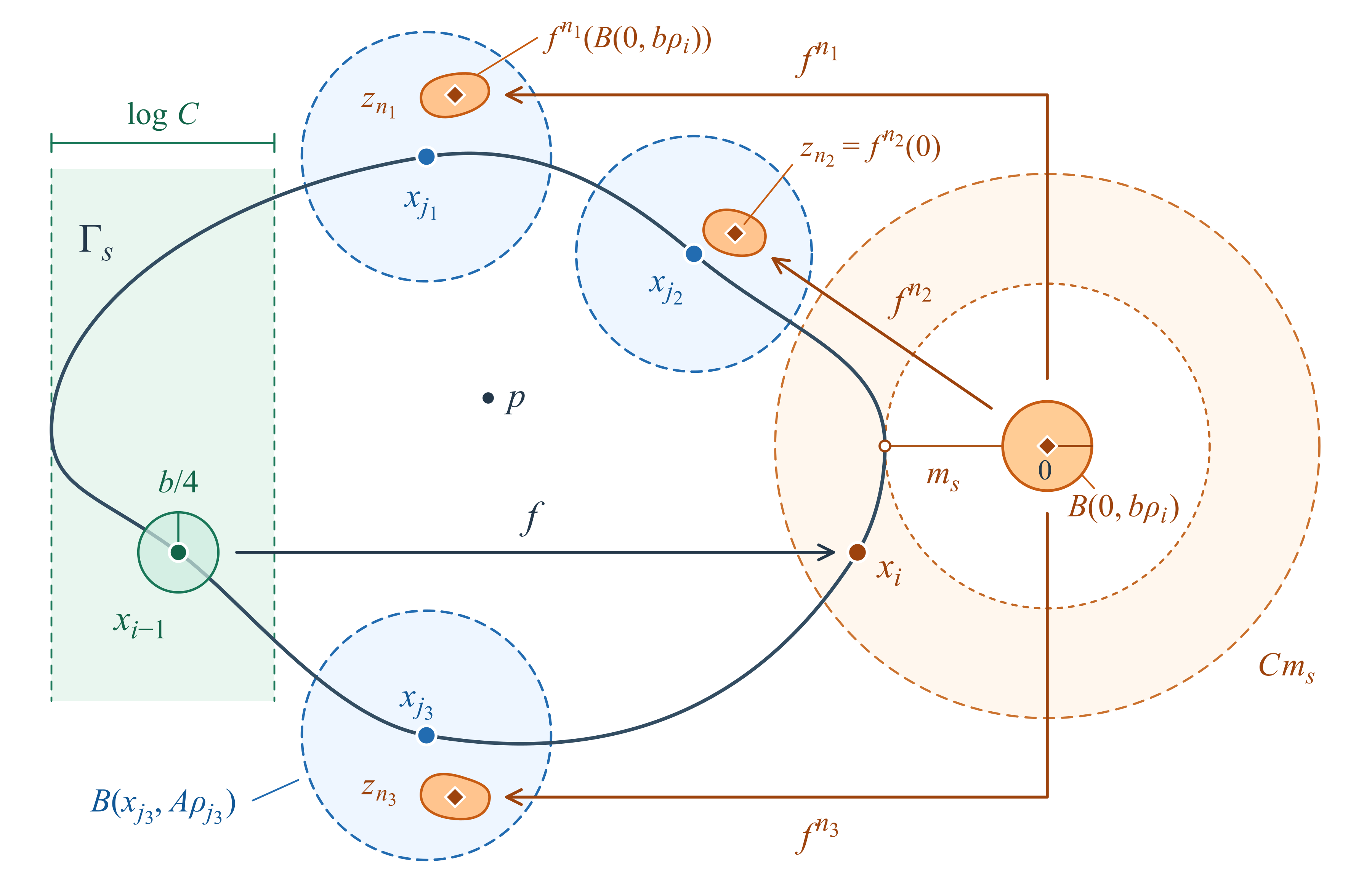}
  \caption[A common disk for several iterates]{For $n_\ell=j_\ell-i$,
  $f^{n_\ell}$ maps $B(0,b\rho_i)$ onto the orange region in the blue
  disk centered at $x_{j_\ell}$.}
  \label{fig:common-orbit}
\end{figure}

Thus the same disk $B(0,b\rho_i)$ works in \eqref{eq:disks} for at least
$cN$ iterates (see Figure~\ref{fig:common-orbit}).

\begin{proposition}\label{prop:common}
There exist an integer $H\ge1$ and a constant $c>0$, depending only
on $M$, with the following property. For every $s\ge2$ one can find
$0\le i<N$ and a set $\mathcal N\subset\{0,\ldots,N-1-i\}$ with
$|\mathcal N|\ge cN$ such that, for all \(n\in\mathcal N\),
\[
 f^n\bigl(\overline{B(0,m_{s+H})}\bigr)
 \subset B(x_{i+n},A\rho_{i+n}).
\]
\end{proposition}

\begin{proof}
Let $C_0=1+C$, with $C$ from Lemma~\ref{lem:common}.
For each $t\ge2$, apply Lemma~\ref{lem:common} to the orbit on $\Gamma_t$.
The predecessor $q_t=x_{i-1}\in\Gamma_t$ of the selected point $x_i$
satisfies
\[
 \rho(q_t)\ge b\quad\text{and}\quad m_t\le |f(q_t)|=|x_i|<C_0m_t,
\]
where the first inequality follows from \eqref{eq:disks}.

Choose an integer $H\ge1$ such that
\[
 H+1>C_{1,b}\left(1+\log\frac{2C_0}{b^2}\right),
\]
where $C_{1,b}$ is the constant in
Lemma~\ref{lem:packing}\textup{(a)} for $\sigma=1$. Thus $H$ depends
only on $M$. We claim that
\begin{equation}\label{eq:shrink}
 m_{s+H}\le\tfrac12 b^2m_s\quad\text{for}\quad s\ge2.
\end{equation}
Indeed, suppose that $m_{s+H}>\tfrac12 b^2m_s$. For $k=0,\ldots,H$,
monotonicity of $m_t$ and the choice of $q_{s+k}$ give
\[
 \tfrac12 b^2m_s<m_{s+H}\le m_{s+k}\le |f(q_{s+k})|
 <C_0m_{s+k}\le C_0m_s.
\]
By \eqref{eq:depth}, all $H+1$ points $q_{s+k}$ lie in the strip
\[
 \log\bigl(\tfrac12 b^2m_s\bigr)<\re w-\re p<\log(C_0m_s)
\]
of width $\log(2C_0/b^2)$. Since $\hyp(p,q_{s+k})=s+k$, the reverse triangle
inequality gives $\hyp(q_{s+k},q_{s+\ell})\ge|k-\ell|$.
This contradicts Lemma~\ref{lem:packing}\textup{(a)} and proves
\eqref{eq:shrink}. Since $0<b^2/2<1$, iteration gives
$m_{2+kH}\le(b^2/2)^k m_2\to0$ as $k\to\infty$, and monotonicity
yields $m_s\to0$ as $s\to\infty$.

Now fix $s\ge2$ and the corresponding index $i$ on $\Gamma_s$.
By Lemma~\ref{lem:common}, the set
\[
 \mathcal N=\{j-i:j\in\mathcal G,\ i_j=i\}
 \subseteq\{0,\ldots,N-1-i\}
\]
has at least $cN$ elements, since distinct $j$ give distinct $j-i$.
Since $m_s\le |x_i|$, it follows from \eqref{eq:shrink},
\eqref{eq:disks} and \eqref{eq:conf} that
\[
 m_{s+H}\le\tfrac12 b^2m_s<b^2|x_i|
 \le b|x_i|\rho_{i-1}=b\rho_i.
\]
Thus $\overline{B(0,m_{s+H})}\subset B(0,b\rho_i)$.
For each $n\in\mathcal N$, the desired inclusion follows from
\eqref{eq:disks} with $j=i+n$.
\end{proof}

\section{Access to the asymptotic value and to infinity}\label{sec:landing}

For each integer $k\ge1$, choose any $\zeta_k\in\T$ such that
$w_k=\psi_{\zeta_k}(k)$ satisfies $|w_k|=m_k$. To compare the
minimizing directions on consecutive circles, we close pairs of
truncated rays with two chords, one in the linearizing disk and
one in the plane.

\begin{lemma}\label{lem:adjacent}
For every such choice and every $k\ge H+2$, with $H$ as in
Proposition~\ref{prop:common}, we have
\[
 \angd(\zeta_k,\zeta_{k+1})\le C e^{-k}.
\]
\end{lemma}

\begin{proof}
Write $d=\angd(\zeta_k,\zeta_{k+1})$. We may assume $0<d\le1/2$.
Let $s=k-H\ge2$ and $N=N(s)$.
Since $ e^s\le2N$, it suffices to bound $Nd$ in terms of $M$.

\medskip

\step{Step 1. Choosing a common scale}
Since $|w_{k+1}|\le |w_k|=m_{s+H}$, both $w_k$ and $w_{k+1}$ lie in
$\overline{B(0,m_{s+H})}$. Applying Proposition~\ref{prop:common} at $s$,
we obtain $i$ and $\mathcal N$ with $|\mathcal N|\ge cN$ such that
$f^n(w_k)$ and $f^n(w_{k+1})$ lie in $B(x_{i+n},A\rho_{i+n})$ for
every $n\in\mathcal N$. By convexity, the straight segment $\mathcal{C}_n$
joining these two images satisfies
\begin{equation}\label{eq:segment}
 \mathcal{C}_n\subset B(x_{i+n},A\rho_{i+n}).
\end{equation}
We do not require $\mathcal{C}_n\subset\Delta$.

Partition $\R/\Z$ into $\lceil2/d\rceil\le3/d$ equal half-open
intervals. For one of them, the set $\mathcal N'$ of indices
$n\in\mathcal N$ with $n\alpha$ modulo one in that interval satisfies
\[
 |\mathcal N'|\ge d|\mathcal N|/3\ge cNd.
\]
By \eqref{eq:orbit}, $\xi_{i+n}=p^n\xi_i$. Since the chosen interval
has length at most $d/2$, for $n,n'\in\mathcal N'$ we have
\[
 \angd(\xi_{i+n},\xi_{i+n'})=\norm{(n-n')\alpha}\le d/2.
\]
As $\sinh s\le N$, $\arsinh x\le\log(1+2x)$ for $x\ge0$, and
$1+\pi Nd\le(2+Nd)^2$, \eqref{eq:circle} and \eqref{eq:distortion} give
\[
 |\log\rho_{i+n}-\log\rho_{i+n'}|
 \le 2\hyp(x_{i+n},x_{i+n'})
 \le 4\arsinh(\pi Nd/2)\le C\log(2+Nd).
\]
Thus the values $\rho_{i+n}$ for $n\in\mathcal N'$ lie in at most
$2+C\log(2+Nd)/\log 2$ dyadic intervals $[2^\ell,2^{\ell+1})$ with
$\ell\in\Z$. Choose $\ell$ so that
\[
 \mathcal N_\ell=\{n\in\mathcal N':2^\ell\le\rho_{i+n}<2^{\ell+1}\}
\]
has maximal cardinality. Since $\log(2+Nd)\ge\log 2$, we have
\begin{equation}
\begin{split}
 2+\frac{C\log(2+Nd)}{\log 2}
 \le&~\frac{2\log(2+Nd)}{\log 2}+\frac{C\log(2+Nd)}{\log 2} \\
 =&~\frac{2+C}{\log 2}\log(2+Nd).
 \end{split}
\end{equation}
Hence
\[
 m=|\mathcal N_\ell|\ge\frac{cNd}{\log(2+Nd)}.
\]

\medskip

\step{Step 2. Constructing the closed paths}
Put $u=s-\log(2+Nd)$. Since $2+Nd\le2+ e^s/2< e^s$, we have $0<u<s$.
Using $ e^s\le2N$, we obtain
\[
 \sinh(u)d\le\frac{ e^u d}{2}
 =\frac{ e^s d}{2(2+Nd)}
 \le\frac{Nd}{2+Nd}<1.
\]
Moreover, since $s=k-H$, we have
\begin{equation}\label{eq:cut}
 k+1-u=H+1+\log(2+Nd).
\end{equation}

\begin{figure}[H]
	\centering
	\includegraphics[width=.78\linewidth]{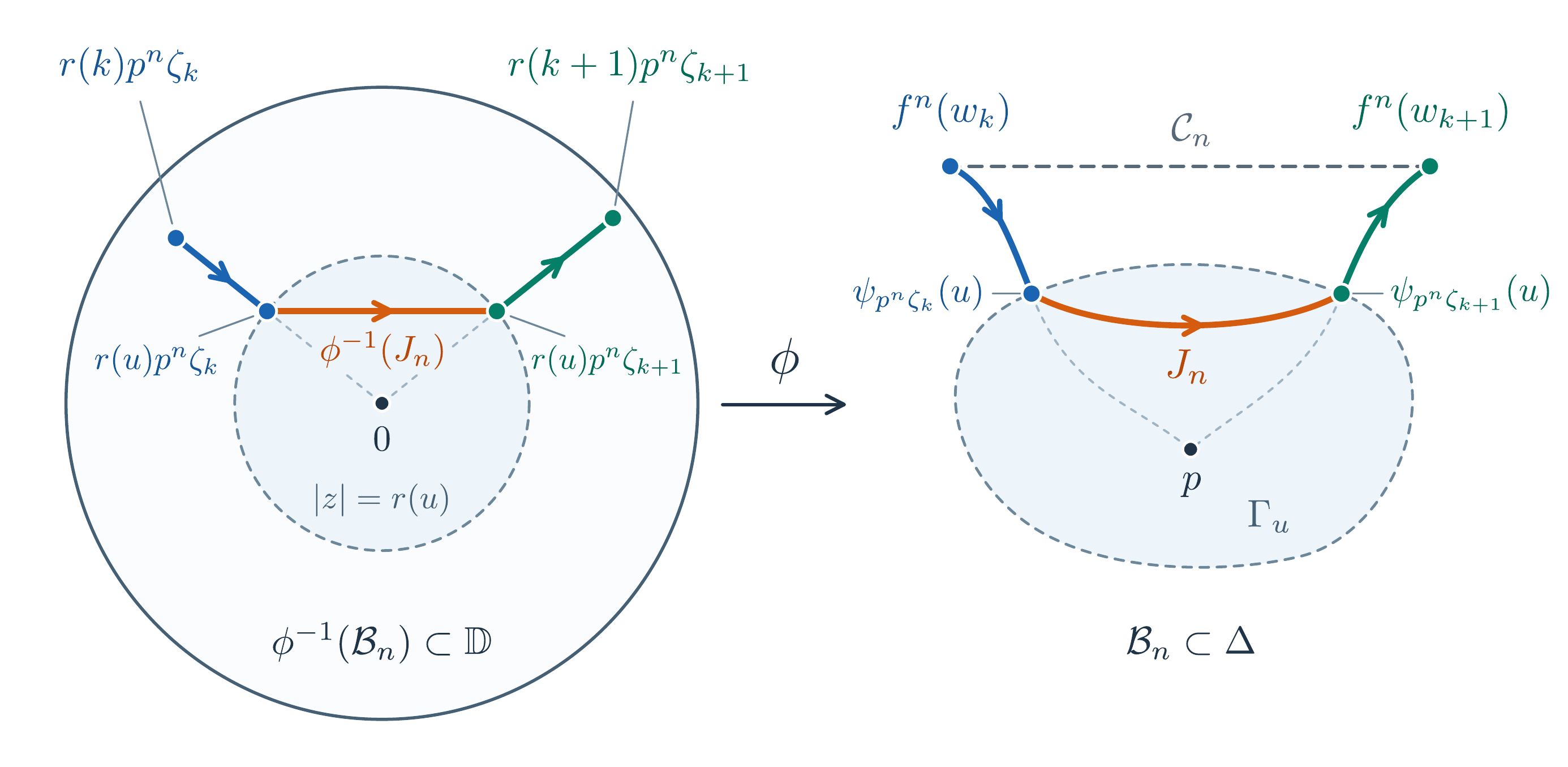}
	\caption[The arc $\mathcal{B}_n$ and its preimage]{The map $\ph$ sends
		the orange chord to $J_n$. The dashed segment $\mathcal{C}_n$ joins the
		endpoints of $\mathcal{B}_n$.}
	\label{fig:chord}
\end{figure}

For $n\in\mathcal N_\ell$, let $J_n$ be the image under $\ph$ of the
straight chord from $r(u)p^n\zeta_k$ to $r(u)p^n\zeta_{k+1}$.
By \eqref{eq:conj}, the endpoints of $\mathcal{C}_n$ are $\psi_{p^n\zeta_k}(k)$
and $\psi_{p^n\zeta_{k+1}}(k+1)$. Join them inside $\Delta$ by following
the first ray inward to time $u$, crossing to the second ray along $J_n$,
and following it outward to time $k+1$ (see Figure~\ref{fig:chord}).
The resulting arc $\mathcal{B}_n$ is simple,
since the chord interior lies in $|z|<r(u)$ and the two radial
segments are disjoint in $|z|\ge r(u)$.

The hyperbolic length of $J_n$ is at most
\[
 \frac{2}{1-r(u)^2}\,2r(u)\sin(\pi d)
 \le 2\pi\sinh(u)d<2\pi.
\]
By \eqref{eq:cut}, each radial part has hyperbolic length at most
$H+1+\log(2+Nd)$. Since $H$ depends only on $M$, the hyperbolic
length of $\mathcal{B}_n$ is at most $C\log(2+Nd)$. The closed path
$\mathcal L_n=\mathcal{B}_n\cup \mathcal{C}_n$ need not be simple.

\medskip

\step{Step 3. An intersection for each pair}
For distinct $n,n'\in\mathcal N_\ell$ we claim that
\begin{equation}\label{eq:pair}
 \mathcal{C}_n\cap\mathcal L_{n'}\ne\varnothing\quad\text{or}\quad
 \mathcal{C}_{n'}\cap\mathcal L_n\ne\varnothing.
\end{equation}
By irrationality and the choice of $\mathcal N'$,
$0<\gamma=\norm{(n-n')\alpha}\le d/2$.
Orient the circle so that the turn from $\zeta_k$ to
$\zeta_{k+1}$ is $d$. After interchanging $n,n'$ if necessary
and taking $p^n\zeta_k$ as the angular origin, the two chords
join angles $0,d$ and $\gamma,d+\gamma$, respectively.
Since $0<\gamma<d<d+\gamma<1$, their endpoints alternate.
Thus the chords cross transversely exactly once, even when $d=1/2$.
The four radial segments are disjoint
and avoid the chord interiors. By conformality and injectivity of
$\ph$, the arcs $\mathcal{B}_n$ and $\mathcal{B}_{n'}$ therefore have a single
transverse intersection $z$.

Suppose \eqref{eq:pair} fails. Then $\mathcal L_n\cap\mathcal L_{n'}=\{z\}$ and
$z\notin \mathcal{C}_n\cup \mathcal{C}_{n'}$. For each $h\in\{n,n'\}$, take the closure
of the component of $\mathcal{B}_h\setminus \mathcal{C}_h$ containing $z$.
Since $\mathcal{B}_h$ is simple with both endpoints on $\mathcal{C}_h$, this is a
subarc meeting $\mathcal{C}_h$ only at its two distinct endpoints.
Joining them by the intervening subsegment of $\mathcal{C}_h$ gives a Jordan
curve in $\mathcal L_h$. These two Jordan curves meet only at $z$, where they cross
transversely. This is impossible by the Jordan curve theorem.
This proves \eqref{eq:pair}.

\medskip

\step{Step 4. Counting pairs}
The centers $x_{i+n}$, with $n\in\mathcal N_\ell$, have pairwise hyperbolic
distance at least $\sigma(M,1)$ by Lemma~\ref{lem:orbit}.
Since $2^\ell\le\rho_{i+n}<2^{\ell+1}$, Lemma~\ref{lem:packing}\textup{(b)} bounds
the number of these centers in any disk of radius $D\cdot 2^\ell$ by a
constant depending only on $M$ and $D$.

Fix $n'\in\mathcal N_\ell$. We count the indices $n\ne n'$ in
$\mathcal N_\ell$ for which $\mathcal{C}_n$ meets $\mathcal L_{n'}$.
If $\mathcal{C}_n$ meets $\mathcal{C}_{n'}$, then \eqref{eq:segment} gives
$|x_{i+n}-x_{i+n'}|<4A\cdot 2^\ell$, so there are at most $C$ such indices.

Divide $\mathcal{B}_{n'}$ into at most $C\log(2+Nd)$ subarcs of hyperbolic length
at most one. If $\mathcal{C}_n$ meets such a subarc $E$ at $w$, then
$w\in\Delta$ and, by \eqref{eq:koebe} and \eqref{eq:segment},
\[
 \rho(w)\le4\dist(w,\partial\Delta)
 \le4\bigl(|w-x_{i+n}|+\rho_{i+n}\bigr)<8(A+1)\cdot 2^\ell.
\]
By \eqref{eq:distortion}, $\sup_E\rho\le e^2\rho(w)\le C\cdot 2^\ell$.
Since $E$ has hyperbolic length at most one, its Euclidean length satisfies
\[
 \operatorname{length}_{\mathrm{Euc}}(E)
 =\int_E|\dd z|
 =\tfrac12\int_E\rho(z)\,\dd s_\Delta
 \le\tfrac12\bigl(\sup_E\rho\bigr)\int_E\dd s_\Delta
 \le C\cdot 2^\ell.
\]
Fix an endpoint $v$ of $E$. If $\mathcal{C}_n$ meets $E$, then
$x_{i+n}\in B(v,(2A+C)\cdot 2^\ell)$. By
Lemma~\ref{lem:packing}\textup{(b)} with $r=2^\ell$ and $D=2A+C$,
\[
 \#\{n\in\mathcal N_\ell:\mathcal{C}_n\cap E\ne\varnothing\}\le C.
\]

\enlargethispage{.75\baselineskip}
Thus for each $n'$ at most $C\log(2+Nd)$ distinct indices $n\ne n'$ satisfy
$\mathcal{C}_n\cap\mathcal L_{n'}\ne\varnothing$. By \eqref{eq:pair}, each unordered
pair contributes at least one such ordered pair. Hence
\[
 \binom{m}{2}\le Cm\log(2+Nd).
\]
Combining this with the lower bound for $m$ from Step~1 gives
\[
 \frac{cNd}{\log(2+Nd)}\le m\le C'\log(2+Nd).
\]
Thus $Nd\le C\log^2(2+Nd)$. Since $\log^2(2+Nd)=o(Nd)$ as $Nd\to\infty$,
$Nd$ is bounded in terms of $M$. Using $ e^s\le 2N$ and $s=k-H$, we obtain
\[
 d\le\frac{C}{N}\le 2C e^{-s}=2C e^H e^{-k}\le C' e^{-k}.\qedhere
\]
\end{proof}

We now use the angular estimate to find an internal ray landing at
$0$. Its first two pullbacks will give access to infinity.

\begin{proof}[Proof of Theorem~\ref{thm:landing}]
For integers $\ell>k\ge H+2$, Lemma~\ref{lem:adjacent} gives
\[
 \angd(\zeta_k,\zeta_\ell)
 \le\sum_{j=k}^{\ell-1}\angd(\zeta_j,\zeta_{j+1})
 \le C\sum_{j=k}^\infty e^{-j}\le C' e^{-k}.
\]
Thus the sequence $\{\zeta\}_{k\geq H+2}$ is Cauchy in $\T$ and converges to some $\xi_*\in\T$.
Letting $\ell\to\infty$ gives $\angd(\zeta_k,\xi_*)\le C' e^{-k}$.

For $t\ge H+2$, let $k=\lfloor t\rfloor$. Since $\psi_{\xi_*}$ is
parametrized by hyperbolic arclength and $w_k=\psi_{\zeta_k}(k)$,
the triangle inequality and \eqref{eq:circle} give
\[
 \begin{aligned}
  \hyp(\psi_{\xi_*}(t),w_k)
  &\le t-k+\hyp(\psi_{\xi_*}(k),w_k)\\
  &\le 1+2\pi\sinh(k)\angd(\xi_*,\zeta_k)\le C.
 \end{aligned}
\]
By \eqref{eq:distortion},
\[
 |\psi_{\xi_*}(t)|\le e^{2C}|w_k|= e^{2C}m_k
 \longrightarrow0\quad\text{as}\quad t\to\infty,
\]
since $m_k\to0$ by \eqref{eq:shrink}.
As $r$ is strictly increasing and $\ph$ is univalent,
\eqref{eq:radial} defines a continuous injection
$\psi_{\xi_*}:[0,\infty)\to\Delta$. This ray lands at $0\notin\Delta$,
proving that $0$ is accessible from $\Delta$.
\end{proof}

\begin{proof}[Proof of Theorem~\ref{thm:sep}]
Let $\psi_{\xi_*}$ be the internal ray landing at $0$ constructed
in the proof of Theorem~\ref{thm:landing}. Set
$\gamma_-=\psi_{\xi_*/p}$ and $\gamma_+=\psi_{\xi_*/p^2}$.
By \eqref{eq:conj}, $f\circ\gamma_-=\psi_{\xi_*}$ and
$f\circ\gamma_+=\gamma_-$. Applying \eqref{eq:depth} successively
as $t\to\infty$ gives
\[
 \begin{aligned}
  \re\gamma_-(t)&=\re p+\log|\psi_{\xi_*}(t)|\longrightarrow-\infty,\\
  \re\gamma_+(t)&=\re p+\log|\gamma_-(t)|\longrightarrow+\infty,
 \end{aligned}
\]
since the first limit implies $|\gamma_-(t)|\to\infty$.
Thus both rays give access to infinity.

Let $\Lambda\subset\Delta$ be the union of the two rays.
Since $p\ne1$, their directions are distinct, so injectivity of
$\ph$ implies that they meet only at $p$. Adjoining $\infty$ to
each ray gives two simple arcs in $\bC$ with common endpoints
$p$ and $\infty$ and disjoint interiors. Hence
$\Lambda\cup\{\infty\}$ is a Jordan curve. By the Jordan curve
theorem, $\C\setminus\Lambda$ has two components $U$ and $V$,
each with boundary $\Lambda$ in $\C$.

Choose a regular value $a$ of $t\mapsto\re\gamma_-(t)$ on
$(0,\infty)$ such that $a<\min_{t\ge0}\re\gamma_+(t)$.
The minimum exists since $\re\gamma_+(t)\to+\infty$. Such an $a$
exists because the nonconstant real analytic function $\re\gamma_-$
has isolated critical points and hence at most countably many
critical values. The line $\re w=a$ misses $\gamma_+$ and meets
$\gamma_-$ transversely. Since $\re\gamma_-(0)=\re p>a$ and
$\re\gamma_-(t)\to-\infty$, the zeros of $\re\gamma_-(t)-a$ lie in
a compact subinterval of $(0,\infty)$. They are simple and hence
finite in number. Each changes the sign of the function, so their
number is odd.

Near each crossing, $\Lambda$ is a single smooth arc. Its two local
sides lie in different components since the crossing belongs to
both $\partial U$ and $\partial V$. Thus, as we move up the vertical
line $\re w=a$, we pass from one component to the other at each
crossing. Since the number of crossings is odd, the two open rays
on this line, one above the highest crossing and the other below
the lowest, lie in different components.

Both $U$ and $V$ meet $\Delta$ since $p\in\Delta$ lies on their
common boundary. Each contains one of these rays and hence two
points differing by $2\pi\ii$. These points have the same image
under $f$ and hence cannot both lie in $\Delta$, where $f$ is
injective.
Since each of the connected sets $U$ and $V$ meets both $\Delta$ and $\mathbb C\setminus\Delta$, each must intersect $\partial\Delta\subset J(f)$. Since $\Lambda\subset\Delta$, the
sets $U\cap J(f)$ and $V\cap J(f)$ are disjoint nonempty relatively
open sets covering $J(f)$. Thus $J(f)$ is disconnected in $\C$.
\end{proof}

\bibliographystyle{amsalpha}
\bibliography{E:/Latex-model/Ref1}

\end{document}